\documentclass[a4paper,11pt]{article}
\usepackage[T1]{fontenc}
\usepackage{lmodern,amsmath,amssymb,amsthm,graphicx,booktabs}
\usepackage[margin=29mm]{geometry}
\usepackage[hidelinks]{hyperref}
\newtheorem{theorem}{Theorem}
\newtheorem{lemma}[theorem]{Lemma}
\newtheorem{property}[theorem]{Property}
\newtheorem{proposition}[theorem]{Proposition}
\newcommand{\HH}{\mathcal{H}}
\newcommand{\DD}{\mathcal{D}}

\DeclareMathOperator{\dist}{dist}
\title{Short cycles in 2-factors of bridgeless\\ planar cubic graphs}
\author{Lina Ba$^{1}$, Lili Hao$^{2}$, Weihua He$^{3}$, Weihua Yang$^{2,*}$}
\date{}
\begin{document}
\maketitle
\vspace{-2.5em}
\begin{center}\small
$^{1}$School of Finance and Mathematics, Huainan Normal University,\\
Huainan, Anhui 232038, China\\[3pt]
$^{2}$Department of Mathematics, Taiyuan University of Technology,\\
Taiyuan, Shanxi 030024, China\\[3pt]
$^{3}$School of Applied Mathematics, Guangdong University of Technology,\\
Guangzhou, Guangdong 510006, China\\[5pt]
$^{*}$Corresponding author. E-mail: \href{mailto:yangweihua@tyut.edu.cn}{\texttt{yangweihua@tyut.edu.cn}}
\end{center}
\begin{abstract}
Diwan conjectured that every bridgeless planar cubic graph has a 2-factor with a cycle of length at most \(8\). In this paper, we prove that every bridgeless planar cubic graph has a 2-factor containing a cycle of length at most eight. Moreover, for simple, triangle-free, cyclically 4-edge-connected planar cubic graphs, the short cycle can be chosen to avoid any prescribed vertex. The tetrahedral fullerene on 28 vertices shows that the bound is best possible even for graphs of girth five. 
\end{abstract}

\section{Introduction}\label{sec:1}

~~~~A 2-factor of a graph is a spanning 2-regular subgraph, whose components are cycles.
For a graph $G$ with a 2-factor, put
\[
 s(G)=\min_{F\text{ a 2-factor of }G}\ \min_{C\in\omega(F)}|V(C)|,
\]
where $\omega(F)$ denotes the set of components of $F$. Throughout, graphs are finite, nonempty and loopless; parallel edges are allowed and form 2-cycles. By Petersen's theorem \cite{ref14}, every
bridgeless cubic graph has a perfect matching and hence a 2-factor, so the central issue is not
existence but the cycle lengths of 2-factors; these lengths link perfect matchings, Hamiltonian
cycles, the Four Color Theorem \cite{ref15} and the associated decision problems are
NP-complete \cite{ref5}. A connected 2-factor is a Hamiltonian cycle, in which case the graph is
Hamiltonian. Diwan \cite{ref3} established that every connected bridgeless planar cubic graph of order at least six admits a disconnected 2-factor, and proposed the question of whether \(s(G)\) is bounded above by an absolute constant; note that disconnectedness by itself implies only \(s(G)\le |V(G)|/2\). Further, Diwan \cite{ref3} conjectured that every bridgeless cubic planar
graph has a 2-factor with a cycle of length at most some constant $k$ (possibly 8), while
Barnette \cite{ref1} conjectured that every 3-connected cubic bipartite planar graph is
Hamiltonian. Since simple bridgeless cubic planar graphs have girth 3, 4, or 5, whereas simple
cubic bipartite planar graphs have girth 4, short cycles and local cut structures are the common
core of both problems \cite{ref3,ref6}. Our main theorem settles Diwan's boundedness question.

\begin{theorem}\label{th:1}
Every bridgeless planar cubic graph $G$ satisfies $s(G)\le 8$. Equality occurs for a simple graph
of girth five.
\end{theorem}

For general cubic graphs, Kawarabayashi et al. \cite{ref10}, Kano--Lee--Suzuki \cite{ref9}, Du
\cite{ref4}, and Kündgen--Richter \cite{ref11} established $\{C_n\mid n\ge 4\}$-, $\{C_n\mid
n\ge 6\}$- (sharp), and $\{C_n\mid n\ge 5\}$-factors, as well as long-cycle 2-factor structures
for non-Hamiltonian 2-connected cubic graphs, respectively. In the planar setting, Diwan
\cite{ref3} showed that every bridgeless cubic planar graph except $K_2^3$ and $K_4$ has a
disconnected 2-factor; in the cyclically 5-edge-connected case, his argument \cite{ref3}
realizes either a pentagonal face or its symmetric difference with an adjacent pentagon (see
also \cite{ref13} for the unrooted consequence and \cite{ref2} for a prescribed-chord
constraint). For Barnette's conjecture, Tait's original statement \cite{ref15} was disproved by
Tutte \cite{ref17}, and its bipartite version by the Horton graph \cite{ref8}, leading Barnette
\cite{ref1} to propose the planar bipartite version; Tutte \cite{ref19} later proved that
4-connected planar graphs are Hamiltonian. For bipartite planar graphs, Zhang \cite{ref20}
proved that every 4-cycle extends to a 2-factor and obtained Hamiltonian or two-cycle 2-factor
results under density conditions on $R_2$--$R_5$ structures or for order $n\le 44$. These
results provide the foundation for studying short-cycle 2-factors via short facial cycles,
cyclic edge-cuts, and Tutte/Hall obstructions.

We call a cycle \emph{realizable} if it is a component of a 2-factor. Since the complement
of a 2-factor in a cubic graph is a perfect matching,
\begin{equation}\label{eq:1}
 C\text{ is realizable in }H\iff H-E(C)\text{ has a perfect matching.}
\end{equation}
For $A\subseteq V(H)$, let $\delta_H(A)$ be the set of edges with exactly one end in $A$, and put
$d_H(A)=|\delta_H(A)|$. A cut is \emph{cyclic}
if both shores contain a cycle, and a graph is \emph{cyclically $k$-edge-connected} if it is
connected and has no cyclic cut of size less than $k$. Let $\HH$ consist of the simple,
triangle-free, cyclically 4-edge-connected plane cubic graphs, with plane embeddings on the sphere.
Our main intermediate result is the following rooted version.

\begin{theorem}\label{th:2}
For $H\in\HH$ and $v\in V(H)$, there is a realizable cycle of length at most eight in $H$ that avoids $v$.
\end{theorem}


In this paper we prove Theorem~\ref{th:1} and establish its sharpness for simple graphs of girth \(5\). Extending Diwan's conjecture \cite{ref3}, we establish the constant-8 bound and its optimality for planar graphs allowing triangles, 4-cycles, and general small edge-cuts. Compared with bipartite planar studies \cite{ref20}, which leverage bipartiteness, 3-connectivity, small order, or local density, our analysis
addresses the extra complexities of non-bipartite marked obstructions, triangle contractions, and 4-cycle-forced configurations, thereby broadening the conclusions to general planar graphs.

\section{Small cuts and matching obstructions}\label{sec:2}

~~~~In this section, We reduce the upper bound in Theorem~\ref{th:1} to Theorem~\ref{th:2} and describe the matching obstructions that arise when a square or a pentagon is not realizable. These results are used to find a short cycle avoiding the prescribed vertex in Sections~\ref{sec:3} and~\ref{sec:4}.

For a vertex set $A$ in a cubic graph,
\begin{equation}\label{eq:2}
  \begin{aligned}d(A)&=3|A|-2|E(H[A])|,\\d(A)&=|A|+2c\quad\text{if }H[A]\text{ is a forest with }c\text{ components.}\end{aligned}
\end{equation}
In particular, a graph in $\HH$ is 3-edge-connected and every 3-edge-cut isolates a vertex. The
same statements hold for $K_4$. Both shores of a cyclic 4-edge-cut are connected, and its edges
form a matching. Indeed, if two of them met at a vertex on one shore, deleting that vertex from
the shore would leave a set with at most three outgoing edges and at least three vertices, with a
cycle still on the other side.

We use three elementary facts about plane cubic graphs in $\HH$. They are 3-vertex-connected,
since in a cubic graph vertex- and edge-connectivity agree up to three. Their facial boundaries
are induced cycles. Every 4- or 5-cycle is facial, as it has no chord and vertices on both sides
would require at least six outgoing edges. Finally, no simple 3-edge-connected plane cubic graph
contains $K_{2,3}$. The three paths between the vertices of degree three in this subgraph delimit
three regions. Each region has at most two available edges to its interior. No such region can
contain a vertex, and the three remaining edge ends cannot be paired among themselves.
Consequently the four external neighbours of a square are distinct.

We use the following form of Hall's theorem \cite{ref7} repeatedly. If $R$ is an
inclusion-minimal deficient subset of one class of a bipartite graph, and $T=N(R)$, then
\begin{equation}\label{eq:3}
  \begin{gathered}|T|=|R|-1,\qquad |N(t)\cap R|\ge 2\quad(t\in T),\\\text{the subgraph induced by }R\cup T\text{ is connected.}\end{gathered}
\end{equation}
The first two assertions follow by removing one vertex of $R$, and the last follows by
considering components. Degrees in a multigraph count multiplicity, whereas neighbours in
\eqref{eq:3} are distinct.

\begin{lemma}\label{th:3}
In a bipartite graph $H\in \HH$ every square is realizable.
\end{lemma}

\begin{proof}
Let the classes on the square $C$ be $\{a_1,a_2\}$ and $\{b_1,b_2\}$. If $H-E(C)$ has no perfect
matching, choose $R,T$ as in \eqref{eq:3} on the side of $a_i$. Both $a_i$ belong to $R$,
since otherwise $3|R|-2>3|T|$. Neither $b_i$ belongs to $T$. Exactly one edge end at $T$ is
unused by the edges from $R$. Thus $(R\setminus \{a_1,a_2\})\cup T$ has three outgoing edges. It
must be a single vertex, giving the $a_i$ a common external neighbour.
\end{proof}

To expand a vertex of a cubic graph, replace it by a triangle, attaching its three former
incident edges at distinct vertices. A perfect matching lifts across any expansion by keeping the
matched edge and matching the remaining two vertices of the triangle. The corresponding component
of the complementary 2-factor grows by two.

\begin{lemma}\label{th:4}
Let \(H\in\HH\) or \(H=K_4\), \(v\in V(H)\) and \(U\subseteq V(H)\setminus\{v\}\) nonempty. If every vertex of \(U\) is expanded into a triangle, then the resulting graph contains a realizable cycle of length at most \(8\) that avoids \(v\).
\end{lemma}

\begin{proof}
If $H$ is nonbipartite, then $H-N[u]$ has a perfect matching for $u\in U$.
Otherwise, Tutte's theorem gives a set $S$ leaving $q\ge |S|+2$ odd components $D$ in $H-N[u]-S$.
Counting their outgoing edges gives
\[ 3|S|+6\le 3q\le\sum_D d(D)\le 3|S|+6. \]
All odd components are singletons, as their complements contain $N[u]$. Equality uses all
available edge ends of $S\cup N(u)$, so that set is independent and there are no even components
by connectivity. It and its complement form a bipartition of $H$. This contradiction proves the
assertion. Expand $u$ and take all three external edges of its triangle together with the
matching of $H-N[u]$. The triangle is a component of the complementary factor and survives the other expansions.

If \(H\) is bipartite and two marks \(u,w\in U\) are adjacent, write \(N(u)=\{w,b_1,b_2\}\) and \(N(w)=\{u,a_1,a_2\}\); then deleting these six vertices leaves a balanced graph. If it has no
perfect matching, take $R,T$ as in \eqref{eq:3} on the side of $u$. Let $r$ count the edges from
$R$ to $\{b_1,b_2\}$. Then $3|R|-r\le 3|T|$ and $3\le r\le 4$. If $r=3$, then $d(R\cup T)=3$,
forcing a single vertex with three edges to two vertices. If $r=4$, exactly one edge end at $T$
is unused, and $d(R\cup T\cup \{b_1,b_2\})=3$, with neither shore a singleton. Both are
impossible. The matching of the remaining graph extends by using all external edges of both
expanded triangles, counting their common edge once.

If \(H\) is bipartite and \(U\) is independent, then Euler's formula yields at least six quadrilateral faces, hence some square avoids \(v\). Apply Lemma~\ref{th:3} and lift its complementary matching. At most two vertices of the square are expanded.
\end{proof}

\begin{proof}[Proof of the upper bound in Theorem~\ref{th:1} using Theorem~\ref{th:2}]
It suffices to consider a connected counterexample $G$, since all other components admit perfect
matchings. We use the strengthened form of Petersen's theorem that each edge of a bridgeless
cubic graph belongs to a perfect matching \cite{ref12}. In particular $|V(G)|>8$. Neither shore of
a 2-edge-cut can have order at most eight. A perfect matching containing one cut edge contains
both by parity, and its complement restricts to a 2-factor on each shore.
Among shores $S$ of cyclic cuts of size at most three with $|S|>3$, choose one of least
cardinality if any exists. We must have $d(S)=3$. Indeed, if $d(S)=2$, deleting a cut endpoint
from $S$ gives a smaller shore of size at least eight with three outgoing edges, still containing
a cycle by \eqref{eq:2}. The two cut edges have distinct ends on either shore by bridgelessness.

Contract the complement of $S$ to a vertex $v$, obtaining $J$. Both shores are connected by
bridgelessness. Contraction preserves bridgelessness and a 2-edge-cut of $J$ would lift to a smaller eligible shore in $G$ on the side avoiding $v$. Thus $J$ is 3-edge-connected and simple.
Every cyclic 3-edge-cut in $J$ has a triangle as its shore avoiding $v$, by minimality. If no $S$
existed, let $J=G$ and choose any $v$. In this case there is no cyclic cut of size at most three,
since $|V(G)|>8$.

Contract all triangles of $J$ avoiding $v$ and mark the contracted vertices. The triangles are
disjoint, since intersecting triangles would give a cut of size at most two or $J=K_4$, whereas
$|V(J)|\ge 6$. The resulting $H$ is 3-edge-connected, cubic, and has at least four vertices.
Indeed, two vertices would mean that $J$ consisted of $v$ and one triangle. Thus $H$ is simple. A
cyclic 3-edge-cut would lift on the side avoiding $v$ to a triangle of $J$ that has already been
contracted, which is impossible. Consequently $H$ belongs to $\HH$ or equals $K_4$. In the latter
case there is a mark.
Apply Lemma~\ref{th:4} if there are marks and Theorem~\ref{th:2} otherwise. We obtain a
realizable short cycle in $J$ avoiding $v$. If $J\ne G$, the complementary matching uses one cut
edge at $v$. In $G/S$, choose a perfect matching containing that edge. Splice the two matchings
along it. The short cycle is unchanged, a contradiction.
\end{proof}

\emph{Matching obstructions at a face.}
It remains to prove Theorem~\ref{th:2}. By \eqref{eq:1}, a face boundary is realizable
precisely when deleting its edges leaves a perfect matching. We first describe what can prevent such a matching.
Fix $H\in \HH$ and a face $Y=y_1\cdots y_m y_1$, where $m\in \{4,5\}$. Let $x_i$ be the neighbour of $y_i$ outside $Y$, with indices taken modulo $m$. We assume the $x_i$ are distinct. In our applications to pentagons they are also independent.

\begin{lemma}\label{th:5}
Suppose \(Y\) is not realizable. Then there exists a set \(P\subseteq V(H)\setminus Y\) containing \(x_1,\ldots,x_m\) such that \((H-E(Y))-P\) has exactly \(|P|+2\) components, all of which are factor-critical. Moreover, If $e=|E(H[P])|$ and
$\DD$ is the set of nonsingleton components, then
\begin{equation}\label{eq:4}
  e+\sum_{D\in\DD}\frac{d(D)-3}{2}=m-3.
\end{equation}
\end{lemma}

\begin{proof}
The edges $y_ix_i$ are forced in any perfect matching of $H-E(Y)$. Hence $L=H-(Y\cup
\{x_1,\ldots,x_m\})$ has no perfect matching. Choose $U\subseteq V(L)$ maximizing $o(L-U)-|U|$ and subject to this maximizing $|U|$, where $o$ counts odd components. The maximum is at least
two by Tutte's theorem \cite{ref18} and parity. There is no even component, since deleting one
vertex from such a component would not decrease the difference. If an odd component $D$ were not
factor-critical, choose $t\in D$ for which $D-t$ has no perfect matching. Adding $t$ and a Tutte
obstruction in $D-t$ to $U$ again does not decrease the difference.

Set $P=U\cup \{x_1,\ldots,x_m\}$. The $y_i$ are now singleton components. If $q$ is the number of
components, $q-|P|$ is even and at least two. Each $D\in \DD$ has minimum internal degree at
least two, and $d(D)$ is odd and at least five. Counting at $P$,
\[ 3|P|-2e=3q-2m+\sum_{D\in\DD}(d(D)-3). \]
Since $2m\le 10$, the difference $q-|P|$ cannot reach four. Substitution gives \eqref{eq:4}.
\end{proof}

Call an edge of $H[P]$ an internal edge of $P$. Contract $Y$ to $y$ and each $D\in \DD$ to $d_D$,
discarding loops, to obtain a plane multigraph $B$. Keep internal edges of $P$ in $B$ for face
counts. After removing them, the graph is bipartite with $y$ and the $d_D$ opposite $P$. We also
use $Q$ for the side opposite $P$ in the variants below. When a matching covers $d_D$ with one
edge, it lifts by matching the rest of $D$ internally. Only this implication is needed.

The graph $B$ is bridgeless, since each cut lifts to a cut in $H$. Euler's formula reads
\begin{equation}\label{eq:5}
  \sum_{f\text{ a face of }B}(6-|f|)=12+2\sum_{t\in V(B)}(\deg_B(t)-3).
\end{equation}
Facial lengths count edge occurrences. We bound contributions at contracted vertices by counting
corners. A face of length four with a repeated vertex in a loopless bridgeless plane graph
consists of two digons meeting at that vertex. Since $y$ has distinct neighbours, such a face cannot occur away from the $d_D$.
Now, we consider whether an adjacent pentagon can turn $Y$ into a longer realizable cycle.

Suppose $Y'=y_1y_2x_2zx_1y_1$ is a pentagonal face. Call $Y'$ admissible for $Y$ if $z$ is a
singleton component of $(H-E(Y))-P$ and neither $x_1$ nor $x_2$ is incident with an internal edge of $P$. The cycle $C=Y\triangle Y'$ has length $m+3$, the symmetric difference is
taken on edge sets.
Starting with $H-E(Y)$, delete $y_1,y_2$ and the edges $x_1z,x_2z$, contract all $D\in \DD$, and
remove internal edges of $P$. Denote the resulting bipartite graph by $J$. It is balanced by
Lemma~\ref{th:5}. Its perfect matching, if one exists, lifts and extends by $y_1y_2$ to a perfect
matching disjoint from $E(C)$.
Suppose no such matching exists. Take $R\subseteq Q$ and $T=N_J(R)$ as in \eqref{eq:3}. The
vertices $x_1,x_2$ have degree one and are outside $T$. Put
\[ L_C=\{z,y_3,\ldots,y_m\},\qquad a=|R\cap L_C|,\qquad h=\sum_{d_D\in R}\frac{d(D)-3}{2}. \]
All vertices of $L_C$ have degree one in $J$. The number of unused edge ends at $T$, counted with
respect to the original cubic degrees, is
\begin{equation}\label{eq:6}
  k=3|T|-\sum_{q\in R}\deg_J(q)=2a-3-2h\ge 0.
\end{equation}
In particular $a\ge 2$. Expand $R\cup T$ and remove its vertices on $C$ to get $W$. Set
$O=V(H)\setminus (W\cup V(C))$. The two edges leaving $C$ at $x_1,x_2$ enter $O$, since their
other ends represent vertices of $Q$ outside $R$. Of the $m+1$ edges leaving $C$, the $a$ edges
at the selected leaves enter $W$. Thus
\begin{equation}\label{eq:7}
  d(W)\le a+k,\qquad d(O)\le m+1-a+k.
\end{equation}
An edge inside $T$ consumes two unused ends. An unselected leaf with its neighbour in $T$ reduces
the second bound by two, using one unused end and removing one possible edge into $O$.
If $z\in R$, connectivity in \eqref{eq:3} gives a path from $z$ to a selected $y_j$ with interior
in $W$. These terminals separate $x_1$ and $x_2$ on the boundary of the disc exterior to the two
faces. A path joining the latter through $O$ would cross the first path. Consequently $O$ has at
least two components and $d(O)\ge 6$.

\begin{lemma}\label{th:6}
For an admissible pentagon, the obstruction above cannot have \(a=2\). Moreover, if \(m=4\), then the \(7\)-cycle \(Y\triangle Y'\) is realizable.
\end{lemma}

\begin{proof}
For $a=2$, we have $k=1$. If $z\notin R$, then $W$ contains two distinct $x_j$ but $d(W)\le 3$. If
$z\in R$, then $d(O)\le 5$, contrary to the separation just proved. For $m=4$ the only remaining
case has $a=3,z\in R$ and $d(O)\le 5$.
\end{proof}

\section{Pentagons on a minimal shore}\label{sec:3}
~~~~The key is to find a cycle lying entirely in \(X\) that is realizable in the whole graph. If the prescribed vertex lies outside \(X\), then such a cycle automatically avoids it. Unless otherwise stated, minimality refers to inclusion.

\begin{proposition}\label{th:7}
Suppose \(H\in\HH\) has at most two squares. Let \(X\) be a minimal shore of a cyclic \(4\)-edge-cut containing no vertex of any square. Then $X$ contains a cycle of length five or eight
realizable in $H$.
\end{proposition}

Throughout this section, we assume the hypotheses of Proposition~\ref{th:7}. We first locate the pentagons in $X$ and control how other cuts can meet $X$.

\begin{lemma}\label{th:8}
For the minimal shore \(X\), no cyclic \(4\)-edge-cut separates two vertices of \(X\). The four vertices $T_X$ in $X$ incident with the cut are independent. There are at least
seven pentagonal faces contained in $X$.
\end{lemma}

\begin{proof}
Every proper subset of $X$ of size at least three has at least five outgoing edges by minimality
and \eqref{eq:2}. Also $|X|\ge 6$ by parity and girth. If a cyclic cut with shore $U$ of boundary
size four splits $X$, the four regions determined by $U,X$ are nonempty, by minimality.
Interchange $U$ and its complement so that $|X\cap U|\ge 3$. Submodularity gives
\[ d(X\cap U)+d(V(H)\setminus(X\cup U))\le 8. \]
The region outside $X\cup U$ is a singleton. Its vertex has at most one edge to $X$ and at most
one to $U$, since both cuts are matchings. This contradicts cubicity. If two vertices of $T_X$
were adjacent, deleting both from $X$ would leave at least four vertices with only four outgoing
edges.

We record a disc count also needed later. Let $A=X$, or let $A\subsetneq X$ contain a cycle and
have $d(A)=5$. Write $t=d(A)$. Both shores are connected, since two components
on either side would require at least six cut edges. Suppose that a bridge of $H[A]$
separates $A$ into $A_1$ and $A_2$. Then
\[
 d(A_1)+d(A_2)=t+2\le7.
\]
By 3-edge-connectivity, one of the two boundary sizes, say $d(A_1)$, equals three.
Since the complement of $A_1$ contains a cycle, $A_1$ is a singleton.
Since no cycle uses a bridge, $A_2$ contains a cycle and $d(A_2)=t-1\le4$, contradicting the minimality
of $X$. Hence $H[A]$ is bridgeless. A cut vertex in a connected subcubic graph
would be incident with a bridge, so $H[A]$ is 2-connected.
Take the face containing the complement as its outer face. Its boundary is a cycle,
and the $t$ degree-two vertices all
lie on it. Write $\ell$ for its length and $f_j(A)$ for the number of inner faces of length $j$.
These are faces of $H$. Summing the vertex degrees and facial lengths and applying Euler's formula, we obtain
\begin{equation}\label{eq:8}
  f_5(A)=\ell+6-2t+\sum_{j\ge7}(j-6)f_j(A).
\end{equation}
At most $\ell -t$ inner faces meet the boundary when $\ell >t$. Indeed, the paths between
successive degree-three boundary vertices each abut just one inner face, and any face meeting a
boundary vertex shares a boundary edge.

For $X$, independence gives $\ell \ge 8$. If $\ell =8$, there are at least six pentagons, only
four of which can meet the boundary. Deleting the boundary leaves a cycle and at most four
outgoing edges. Thus $\ell \ge 9$ and \eqref{eq:8} gives $f_5(X)\ge 7$.

For later use, when $t=5$ in \eqref{eq:8}, a boundary of length five gives only the pentagon
itself. A boundary of length six is impossible, as the unique degree-three boundary vertex would
have to send a bridge into the interior. Thus every such $A$ other than a pentagon contains at
least three pentagonal faces.

We call a pentagon in $X$ interior if it avoids $T_X$. Each vertex of $T_X$ meets only one inner
face, so at least three interior pentagons exist. For any such $Y$, all $x_i$ are in $X$ and
distinct by the exclusion of triangles and squares. They are independent. Indeed, adjacent
indices would give a square. For nonconsecutive indices an edge $x_ix_j$ would cut the exterior
disc of $Y$ into two regions along $y_ix_ix_jy_j$. Both regions contain vertices, because each
open boundary arc has a vertex whose external neighbour is outside the path. The two regions
together have at most five edges to their interiors, three from the other vertices of $Y$ and two
from $x_i,x_j$. Each needs at least three. Finally, every pentagon adjacent to $Y$ lies in $X$,
since otherwise its middle vertex $z$ would receive two edges of the cut.
\end{proof}
The next lemma supplies the square needed in the auxiliary graph of Lemma~\ref{th:10}.

\begin{lemma}\label{th:9}
For a simple \(3\)-edge-connected plane cubic bipartite graph \(K\), let \(y,w\) be distinct cofacial vertices in the same bipartition class. Assume that every \(3\)-edge-cut whose shore contains \(y\) and \(w\) isolates a single vertex on the opposite shore. If at most two quadrilateral faces avoid both \(y\) and \(w\), then at least one such face is incident with \(N_K(y)\).
\end{lemma}

\begin{figure}[htbp]
\centering
\includegraphics[width=\linewidth]{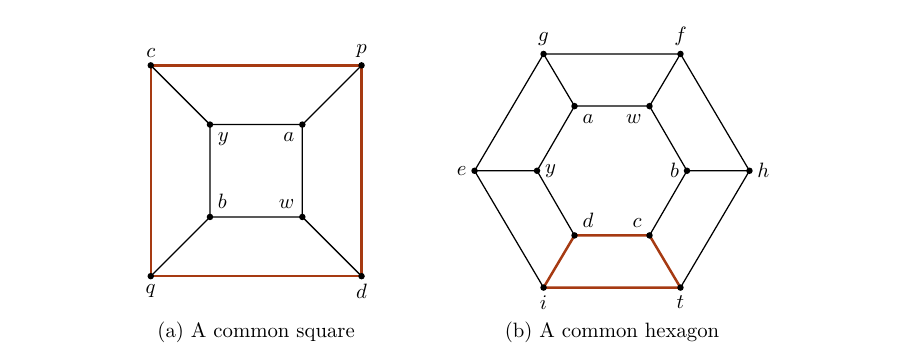}
\caption{The two configurations in Lemma~\ref{th:9}. The heavy square avoids $y,w$ and contains a neighbour of $y$. In (b) the three edges at $t$ are forced by the cut hypothesis.}\label{fig:1}
\end{figure}

\begin{proof}
There are at least six quadrilateral faces by \eqref{eq:5}. At least four distinct ones meet
$\{y,w\}$(see Figure~\ref{fig:1}). 
If $y,w$ share a square $yawby$, one of them meets three squares and the other at least two.
Temporarily call the former $y$. Let $c,d$ be the third neighbours of $y,w$, and $p,q$ those of
$a,b$. These eight vertices are distinct, since $c=d$ or $p=q$ gives a $K_{2,3}$ and all other
coincidences are excluded by the bipartition and degrees. We have $cp,cq$ and at least one of
$dp,dq$. If the other edge were absent, these eight vertices would have at most two outgoing
edges, contradicting 3-edge-connectivity. Hence both edges are present and $K$ is the cube. The
square $cpdqc$ meets the neighbourhoods of both designated vertices.

Otherwise their common face is not a square. Each vertex meets exactly two squares, and equality
in the curvature bound forces all remaining faces to be hexagons. Write the common face as
$yawbcdy$, reversing its orientation if necessary. The third neighbours of $y,w,a,b,d$ are
denoted by $e,f,g,h,i$, respectively. All are off the face, which is induced. Completing the four
squares forces the edges
\( eg,\quad ei,\quad fg,\quad fh. \)
If $e=f$, the vertices $a,e$ have the three common neighbours $y,w,g$. Thus $e\ne f$. The
neighbours $a,e,f$ exhaust the degree of $g$, so $g\ne h,i$. Also $h=i$ would have four
neighbours $b,d,e,f$. This leaves eleven distinct vertices with only three free ends, at $c,h,i$,
all in the same class.

By the cut hypothesis the opposite shore consists of a single vertex $t$. This gives the facial
square $cditc$ through $d\in N_K(y)$.
\end{proof}

\begin{lemma}\label{th:10}
Let $Y$ be an interior pentagon that is not
realizable. If an admissible neighbouring pentagon exists for the representation of
Lemma~\ref{th:5}, some admissible neighbour gives a realizable 8-cycle in $X$ by symmetric
difference with $Y$.
\end{lemma}

\begin{proof}
Choose an admissible neighbour and form $J$ as before Lemma~\ref{th:6}. If $J$ has a perfect
matching, we are done. Otherwise Lemma~\ref{th:6} leaves $a=3$ or $4$.

\emph{Case I. Three selected leaves.} We have $d(O)\le 6$. If $O$ is disconnected, its two components are singletons, each joined to one of $x_1,x_2$. Both represent vertices of $Q$, but the one unselected leaf of $L_C$ must have a neighbour in $P\cap O$ since equality holds in \eqref{eq:7}. Thus $O$ is connected and $z\notin R$ by the disc separation. Hence $x_3,x_4,x_5\in W$. If $h\ge 1$, then $d(W)\le 4$ and $W$ contains a cycle by \eqref{eq:2}. This splits $X$ by a cyclic 4-edge-cut, contrary to Lemma~\ref{th:8}. Thus $h=0$ and $k=3$.

If $T$ contains an internal edge, $d(O)\le 4$. The neighbours in $O$ of $x_1,x_2$ are distinct,
since a common neighbour gives a square through $z$. If $O$ contains a contracted component, it
contains a cycle after expansion. Otherwise those two neighbours belong to $Q$ and are
nonadjacent. So $O$ cannot be just an edge and again contains a cycle. By Lemma~\ref{th:8}, $O$
is disjoint from $X$. The external neighbour of $z$ is in $O$, as otherwise $d(O)\le 2$. Now
$x_1,z,x_2$ all belong to $T_X$, contradicting the independence of $T_X$.

Consequently the three unused ends at $T$ all go to $O\cup \{x_1,z,x_2\}$. Contract this
connected set to $w$, contract $Y$ to $y$, and discard the two edges $yw$. The resulting graph
$K$ is cubic and bipartite. Indeed $h=0$, so all remaining vertices of $Q$ are uncontracted
singletons, and $y,w$ are on their side. The neighbours of $y$ are $x_3,x_4,x_5$, and those of
$w$ are distinct by \eqref{eq:3}. Thus $K$ is simple, and $y,w$ are cofacial after the two edges
are removed.

A cut in $K$ keeping $y,w$ together lifts to a cut of the same size in $H$. This gives the extra
3-edge-cut hypothesis of Lemma~\ref{th:9}. A cut of size at most two separating $y,w$ would lift
to a cut of size at most four, with both shores having at least three vertices and both meeting
$X$. By \eqref{eq:2} it would be cyclic, contradicting Lemma~\ref{th:8}. Hence $K$ is
3-edge-connected. Squares avoiding $y,w$ persist in $H$, so there are at most two such faces,
neither meeting $N_K(y)\subseteq X$. This contradicts Lemma~\ref{th:9}.

\emph{Case II. Four selected leaves.} Now $z\in R$, and $6\le d(O)\le 7-2h$. We have $h=0,k=5$. All leaves are selected, so the only possible losses from the upper bound of seven are pairs of ends of edges inside $T$. Thus $d(O)=7,T$ is independent, and the two components of $O$ have boundary sizes three and four. The first is a singleton in $Q$ adjacent to one of $x_1,x_2$. Write $O_2$ for the other.

If $O_2$ contains a cycle, it is disjoint from $X$ by Lemma~\ref{th:8}. All nonsingleton
components in $\DD$ are contained in $O_2$, and every internal edge of $P$ has an end in $O_2$,
since $T$ is independent and $x_1,x_2$ meet no such edge. Hence $H[X]-V(Y)$ is bipartite. But at
most five other pentagons meet $Y$, since faces meeting at a cubic vertex share an edge.
Lemma~\ref{th:8} leaves at least one pentagon disjoint from $Y$.

It remains possible that $O_2$ is a single edge $pq$. Write $q$ for its endpoint adjacent to
$x_1$ or $x_2$. Then $q\in Q,p\in P$, and the two other edges of $p$ go to $T$. These are
precisely the two internal edges of $P$ by \eqref{eq:4}. There are no contracted nonsingleton
components. In $B$ an odd face contains exactly one of these two edges. As they share a corner at
$p$, there are at most two odd faces. A triangle avoiding $y$ would already be
a triangle in $H$, since only $Y$ was contracted. A triangle through $y$ would
join two of the independent vertices $x_i$. Thus $B$ is triangle-free. The at
most two squares off $y$ contribute at most four to \eqref{eq:5}. If $b_y$ counts square faces at
$y$,
\[ 16\le 4+2+2b_y. \]
Thus all five faces at $y$ are squares. The edge from $x_1$ or $x_2$ to $q$ lies on the other
face at the corresponding edge $yx_i$, so $q$ is opposite $y$ on that face. Neither of the two
neighbours of $y$ on this face can be adjacent to $p$, since $pq$ would complete a triangle. This
gives another admissible pentagon, with $q$ in the role of $z$.

Use this pentagon with the same set $P$. If the single-edge exception recurred, its $P$-endpoint
would again be the common end $p$ of the two internal edges, and the other endpoint its unique
neighbour $q$ in $Q$. But $q$ is on the new 8-cycle, outside the new $O$. This excludes the last
obstruction.
\end{proof}

\begin{proof}[Proof of Proposition~\ref{th:7}]
Suppose the proposition fails. Then no interior pentagon $Y$ is realizable, so we may apply
Lemma~\ref{th:5} to each such $Y$. By Lemma~\ref{th:10}, none has an admissible neighbour. We
show that this is impossible in each of the four cases allowed by \eqref{eq:4}, listed in
Table~\ref{tab:1}.

\begin{table}[htbp]
\centering
\caption{The four cases of \eqref{eq:4} for $m=5$. The last column is the right-hand side of \eqref{eq:5}.}\label{tab:1}
\begin{tabular}{cccc}
\toprule
Case & $e$ & Boundary sizes of members of $\DD$ & Total curvature\\
\midrule
I & 2 & none & 16\\
II & 1 & 5 & 20\\
III & 0 & 7 & 24\\
IV & 0 & $5,5$ & 24\\
\bottomrule
\end{tabular}
\end{table}

A quadrilateral face through $y$ avoiding all $d_D$ expands to a pentagon adjacent to $Y$. Its
two neighbours of $y$ are consecutive in the rotation. If its opposite vertex is in $P$, both
edges of the face at that vertex are internal edges of $P$. Otherwise the opposite vertex
represents a singleton.
We first rule out Cases I--III by counting quadrilateral faces incident with $y$.

\emph{Case I.} The graph $B$ is simple and triangle-free. Each odd face uses an internal edge of $P$, giving at most four odd faces. At most two squares avoid $y$. Hence at least $(16-4-4)/2=4$ squares meet $y$. Of these, at most one uses both internal edges, since those edges would form a two-edge path opposite $y$ with ends among the $x_i$. Among the other squares, each internal edge spoils at most one. Indeed it meets at most one $x_i$ by independence, and at such a vertex only one corner at $yx_i$ can avoid that edge. At least one square therefore yields an admissible neighbour.

\emph{Cases II and III.} Write $D$ for the nonsingleton component and $d$ for its contracted vertex. If $D\cap X=\emptyset$, every pentagon in $X$ disjoint from $Y$ must use an internal edge of $P$. There are at most two such faces, so at least four pentagons in $X$ are adjacent to $Y$. At most one is spoiled by an internal edge, and their middle vertices cannot belong to $D$.
Assume now $D\cap X\ne \emptyset$. Adding to $D$ a vertex with two edges to $D$ decreases the
boundary size by one, and a vertex with three such edges decreases it by three. The enlarged set
contains a cycle and avoids $Y$. Its boundary size must stay above four by Lemma~\ref{th:8}. Thus
in Case II there are no digons and in Case III at most two. Here and below two parallel edges at
a cubic vertex bound at most one digon. All parallel pairs in $B$ arise at contracted members of
$\DD$.

In Case II there are at most two odd faces, and every triangle contains $d$. Faces incident with
$d$ together with the remaining odd faces contribute at most $2\cdot 5+2=12$ to \eqref{eq:5}. In
fact a triangular corner at $d$ adds just one to the allowance of two. Squares off both special
vertices contribute at most four. Thus at least two squares meet $y$ but avoid $d$. At most one
is spoiled by the unique internal edge of $P$. In Case III the graph is bipartite and the faces
at $d$ contribute at most $2\cdot 7+2\cdot 2=18$. At least one square meets $y$ and avoids $d$.
Both cases yield an admissible neighbour.

\emph{Case IV.} For every interior pentagon $Y$, only Case IV remains. Each of the two nonsingleton components has five outgoing edges. Any pentagon adjacent to $Y$ would be admissible, since its middle vertex has two neighbours in $P$ and hence cannot belong to a nonsingleton factor-critical component. Thus the assumed failure implies
\begin{equation}\label{eq:9}
  \text{No interior pentagon meets any other pentagonal face.}
\end{equation}
Fix an interior pentagon $Y$ and denote the two components by $D_1,D_2$, with contracted vertices
$d_1,d_2$. At least one component meets $X$, since otherwise $H[X]-V(Y)$ is bipartite, contrary
to \eqref{eq:9} and Lemma~\ref{th:8}. Say $D_1$ meets $X$. As in Case II, $d_1$ is incident with
no digon. The vertex $d_2$ is incident with at most one, since two repeated neighbours added to
$D_2$ would leave at most three outgoing edges. A triple neighbour is excluded for the same
reason.

We claim that the faces incident with $d_1$ or $d_2$ contribute at most 20 in total. Without a
digon this follows immediately. If there is a digon $d_2p$, let $q$ be the third neighbour of
$p$. The extra two units at the digon are offset if either flanking face has length at least six.
Otherwise the flanking faces have boundaries $d_2pqp_jd_2$ for $j=1,2$, with $p_1\ne p_2$ since
the two corners at $q$ use different edges after $qp$. If $q$ is ordinary, adding $p,q,p_1,p_2$
to $D_2$ gives at most $5+12-14=3$ outgoing edges, although the complement contains $Y$. If
$q=y$, then $p\in X$ and the cyclic four-cut at $D_2\cup \{p\}$ splits $X$. If $q=d_1$, the two
squares are each counted at both special vertices, offsetting the excess. This proves the claim.

Since $B$ is bipartite and has total curvature 24, at least two squares avoid $d_1,d_2$. They
avoid $y$ as well, by the absence of admissible neighbours. They are distinct original squares in
$H$. There are at most two, so neither $D_i$ meets either square. For $D'=D_i\cap X$ we obtain
\begin{equation}\label{eq:10}
  d(D')\le d(X)+d(D_i)-d(X\cup D_i)\le5,
\end{equation}
because the complement of the union still contains a square. This argument applies to the
representation of any interior pentagon chosen below.

To exclude this last case, we apply \eqref{eq:10} inside a smaller set with five outgoing edges.
Choose $A\subsetneq X$ of minimum cardinality with $d(A)=5$ containing at least two pentagonal
faces. Deleting any one vertex of $T_X$ from $X$ shows that such a set exists. The discussion
after Lemma~\ref{th:8} gives at least three pentagons in $A$. The five degree-two vertices of
$H[A]$ are independent. Deleting two adjacent ones would preserve the boundary size and lose at
most one inner face, since both lie on the same inner face at their common edge. Thus the outer
boundary has length at least ten, and \eqref{eq:8} gives $f_5(A)\ge 6$. Take a pentagon $Y$ in
$A$ avoiding the five degree-two vertices. Then $Y$ is interior in $X$, and $Y$ and all its $x_i$
belong to $A$. From now on use $D_1,D_2$ for this choice of $Y$.

We will use a simple observation. If $D'=D_i\cap X$ is a nonempty forest, it has at most three
vertices by \eqref{eq:10}. Every vertex of internal degree less than two in $D'$ lies in $T_X$,
since $D_i$ has minimum internal degree two. At most one vertex of $D'$ can therefore be outside
$T_X$. An interior pentagon meeting $D_i$ shares an edge with it, because at a common vertex each
subgraph uses at least two of the three edges. Hence a forest $D'$ meets no interior pentagon. If
$D'$ is a pentagon, it meets at most one by \eqref{eq:9}.
\emph{$|X\setminus A|\ge 3$.} Let $r=|A\cap T_X|$. We have
\[ 5\le d(X\setminus A)=d(X)+d(A)-2r=9-2r. \]
Thus $r\le 2$ and at least four pentagons in $A$ are interior in $X$. For either component,
assume $A\cap D'\ne \emptyset$. The proper subset $A\setminus D'$ contains $Y$ and all five
$x_i$, since the latter belong to $P$. Its boundary size is at least six. Indeed, a boundary of
size at most four violates minimality of $X$, and a boundary of size five would enclose at least
three pentagons by the observation after Lemma~\ref{th:8}, violating the choice of $A$. The cut
inequality for set differences gives
\[ d(D'\setminus A)\le d(D')+d(A)-d(A\setminus D')\le4. \]
Since $D'\setminus A$ is a proper subset of $X$, it has at most two vertices. Thus $A\cup D'$ is
proper in $X$ and has boundary size at least five. Submodularity now gives $d(A\cap D')\le 5$.

If $A\cap D'$ contains a cycle, it is a pentagon by minimality of $X$ and $A$ and the disc count.
This intersection meets at most one interior pentagon in $A$ by \eqref{eq:9}. If it is a forest,
it has at most three vertices, so
\[ |D'|=|A\cap D'|+|D'\setminus A|\le3+2=5. \]
It follows that $D'$ itself is a forest or a pentagon. Applying the observation to the whole of
$D'$ is essential here, since a path on three vertices can have its two edges on different faces.
Thus each $D_i$ meets at most one of the interior pentagons in $A$. Besides $Y$ at least three
such pentagons remain. One survives unchanged in the bipartite graph $B$, a contradiction. Hence,
$|X\setminus A|\le 2$.
 
 The outer boundary of $X$ has length at least ten. If its length were nine, at most five inner faces would meet it. Deleting it leaves at least two pentagons and at most five outgoing edges, contrary to minimality of $X$ or the cardinality choice of $A$. Now $f_5(X)\ge 8$, so at least four pentagons are interior in $X$. Each $D'$ avoids $Y$, hence has fewer vertices than $A$. By \eqref{eq:10} and the choices of $X,A$, each is a forest or a pentagon. Again one of the interior pentagons other than $Y$ survives in $B$. This contradiction completes the proof of Proposition~\ref{th:7}.
\end{proof}

\section{Rooted avoidance and sharpness}\label{sec:4}


~~~~Suppose that $H\in \HH$ and $v\in V(H)$ form a counterexample. If $H$ is bipartite, Euler's
formula gives at least six squares, so Lemma~\ref{th:3} applies to one avoiding $v$. In
particular, $H$ is not the cube. No vertex lies on three squares. Otherwise that vertex, its
neighbours and the three opposite vertices (distinct since $K_{2,3}$ is excluded) have at most
three outgoing edges. The cut forces a single remaining vertex, giving the cube.

\begin{property}\label{prop:avoiding-square}
If $(H,v)$ is a counterexample to Theorem~\ref{th:2}, then $H-v$ contains a square.
\end{property}

\begin{proof}
Suppose otherwise. Every square contains $v$, so there are at most two.
Let $n=|V(H)|$ and let $f$ and $f_4$ denote the numbers of faces and
quadrilateral faces, respectively. Since $H$ is cubic and triangle-free,
Euler's formula gives
\[
  3n\ge 5f-f_4=5(n/2+2)-f_4,
  \qquad\text{so}\qquad n\ge 20-2f_4\ge16.
\]

\emph{Case 1. $H$ has a cyclic 4-edge-cut.}
We find a shore of a cyclic 4-edge-cut disjoint from $v$ and from every square.
If $H$ has no square, take the shore of the given cut avoiding $v$.
Otherwise, let $U$ be the union of the vertex sets of all squares.
A single square has four outgoing edges. If there are two squares, they are
facial and share an edge at $v$, so their union has six vertices and at least
seven edges. Thus $|U|\le6$ and $d(U)\le4$ in either case.
Since $H-U$ has at least ten vertices, \eqref{eq:2} shows that it contains a
cycle. Hence $\delta(U)$ is cyclic and $d(U)=4$ by cyclic 4-edge-connectivity.
Its complementary shore $V(H)\setminus U$ has the required property.

Choose an inclusion-minimal cyclic 4-edge-cut shore $X$ inside the chosen shore.
Proposition~\ref{th:7} gives a realizable cycle of length five or eight in $X$.
This cycle avoids $v$, a contradiction.

\emph{Case 2. $H$ has no cyclic 4-edge-cut.}
The preceding argument with $U$ shows that $H$ has no square.
Thus $H$ is cyclically 5-edge-connected and every face has length at least five.
Since $\sum_{F}(6-|F|)=12$, at least twelve faces are pentagons.

Exclude the $t$ pentagons incident with $v$ and all their pentagonal neighbours.
Each of the $t$ pentagons has only three edges not incident with $v$, so at most
$4t$ pentagons are excluded if $t\le2$. If $t=3$, the nine edge incidences
away from $v$ account for at most six distinct neighbouring faces. Indeed, at
the other end of each edge incident with $v$, the third face is counted twice,
and the three pairs of incidences are disjoint. Thus at most nine pentagons
are excluded in all cases.

Choose any remaining pentagon $Y$. It suffices to realize $Y$ or its
symmetric difference with an adjacent pentagon, since all these faces avoid $v$.
We give the details for this fixed $Y$, following the approach of
Diwan~\cite[Case 5]{ref3}. The external neighbours of $Y$ are distinct and
independent by the exterior-disc argument in Lemma~\ref{th:8}, which uses only
3-edge-connectivity and the absence of triangles and squares here.

Suppose $Y$ is not realizable and apply Lemma~\ref{th:5}. We first show that
$Y$ has an admissible neighbour. In Cases I--III of Table~\ref{tab:1} the same
face counts as in Proposition~\ref{th:7} apply. Indeed, there are no squares in
$H$, and enlarging a nonsingleton component by repeated neighbours leaves
both that component's cycle and the complementary cycle $Y$ intact. Thus the
enlarged set has boundary size at least five. This gives no digons in Case II
and at most two in Case III. In Cases I, II and III, respectively, the total
curvatures are $16,20,24$, of which at most $4,12,18$ come from odd faces
or faces at contracted nonsingleton components. Hence at least $6,4,3$
quadrilateral faces, respectively, must meet $y$ and avoid those components.
Case I is impossible since $\deg_B(y)=5$. In Case II at most one of these
faces is spoiled by the internal edge of $P$, and in Case III none is spoiled.
In Case IV neither degree-five vertex can have a repeated neighbour, by the
same cut argument. Together they account for at most 20 of the 24 units of
curvature. At least two quadrilaterals therefore meet $y$ and avoid both
vertices. Each expands to an admissible pentagon.

Choose such a neighbour $Y'$ and form $J$ as in Section~\ref{sec:2}.
If $J$ has no perfect matching, Lemma~\ref{th:6} leaves $a=3$ or $4$.
We adapt the two cases of Lemma~\ref{th:10}, now using cyclic
5-edge-connectivity in place of the minimal-shore hypothesis.

For $a=3$, we have $d(O)\le6$. If $O$ were disconnected, equality would
force two singleton components, both in $Q$, whereas the unselected leaf
would need a neighbour in $P\cap O$, as in Lemma~\ref{th:10}.
Thus $O$ is connected. Disc separation gives $z\notin R$, so $x_3,x_4,x_5\in W$. If $h\ge1$,
then $d(W)\le4$ and \eqref{eq:2} forces a cycle in $W$, contrary to the
cycle $C$ on the other side and cyclic 5-edge-connectivity. Thus $h=0$.
An internal edge of $T$ would give $d(O)\le4$. The two neighbours in $O$
of $x_1,x_2$ are distinct and either $O$ contains a nonsingleton component
of $\DD$ or these neighbours are nonadjacent singletons in $Q$. In either
case $O$ contains a cycle by \eqref{eq:2}, again impossible. Form $K$ as in
Lemma~\ref{th:10}. A cut of size at most two separating $y,w$ would lift to
a cyclic cut of size at most four. Cuts keeping $y,w$ together lift unchanged.
Thus $K$ satisfies the connectivity and cut hypotheses of Lemma~\ref{th:9}.
Every square avoiding both $y$ and $w$ would survive in $H$. There are
therefore no such squares, whereas Lemma~\ref{th:9} guarantees at least one.

For $a=4$, the count in Lemma~\ref{th:10} gives $h=0$, $d(O)=7$ and
two components with boundary sizes three and four. The latter cannot contain
a cycle, so it is a single edge by \eqref{eq:2}. As in the single-edge case
of that lemma, $B$ is triangle-free and has at most two odd faces.
Every quadrilateral must meet $y$, so \eqref{eq:5} gives
$16\le 2+2\deg_B(y)=12$, a contradiction.
Hence $J$ has a perfect matching, and the resulting realizable 8-cycle
$Y\triangle Y'$ avoids $v$.
\end{proof}

By Property~\ref{prop:avoiding-square}, we may fix an arbitrary square $Y$ avoiding $v$.
Since $Y$ is not realizable, Lemma~\ref{th:5} applies. Equation~\eqref{eq:4}
leaves two possibilities.
\begin{description}
\item[Type A.] $P$ has exactly one internal edge $e_0$ and $\DD=\emptyset$.
\item[Type B.] $P$ is independent and $\DD$ consists of a single component $D$ with $d(D)=5$.
\end{description}
Write $d$ for its contracted vertex. An ordinary square is a quadrilateral face of $B$ that
avoids $y$ and also avoids both ends of $e_0$ in type~A or $d$ in type~B. Its boundary is a
square of $H$.

\begin{lemma}\label{th:11}
If a second square shares an edge with $Y$, their symmetric difference is a realizable 6-cycle.
\end{lemma}

\begin{proof}
After relabelling we have $x_1x_2\in E(H)$, so this is type~A with $e_0=x_1x_2$. Delete $y_1,y_2$
from $H-E(Y)$ and ignore $e_0$. The graph is balanced bipartite. In the class $P$ only $x_1,x_2$
have degree below three, and each has degree one. A minimal deficient set on that side must
contain both, with only one unused edge end at its neighbourhood. Neither $y_3$ nor $y_4$ belongs
to the neighbourhood by \eqref{eq:3}. Removing $x_1,x_2$ from the union of the set and its
neighbourhood leaves a set with three outgoing edges, necessarily one vertex. It forms a triangle
with $x_1,x_2$. Thus there is a perfect matching. Adding $y_1y_2$ realizes the claimed symmetric
difference.
\end{proof}

\begin{lemma}\label{th:12}
Let \(S\) be a non-realizable ordinary square. Then \(S\) contains exactly one \(x_i\), and there is a labelling such that \(S=x_1q_1pq_2x_1\) and, after possibly interchanging \(q_1\) and \(q_2\), both \(x_2q_1\) and \(x_4q_2\) are edges. In particular, there are pentagons on the two edges of $Y$ at $y_1$, with middle vertices
$q_1$ and $q_2$.
\end{lemma}

\begin{figure}[htbp]
\centering
\includegraphics[width=\linewidth]{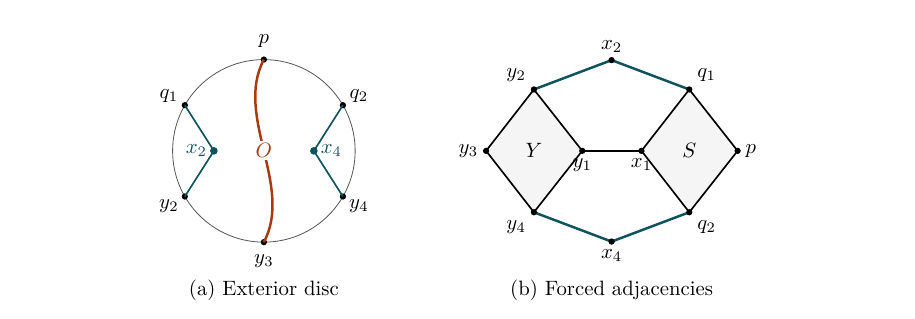}
\caption{The final case of Lemma~\ref{th:12}. The path through $O$ separates the two parts of $W$. Each part reduces to one vertex. Panel (b) shows only the edges needed for the two pentagons.}\label{fig:2}
\end{figure}

\begin{proof}
Write $S=p_1q_1p_2q_2p_1$ with $p_1,p_2\in P$. At most one $x_i$ belongs to $S$. Otherwise two
edges from $Y$ to $S$ meet opposite vertices of $S$. There is no third such edge, since both
remaining vertices of $S$ are in $Q$. The two edges cut the annulus between the squares into two
discs. Each disc contains a vertex off the squares, because one of $q_1,q_2$ sends its third edge
into it. Only four outgoing edges in total are available to the two interiors, which need at
least six.

In $B$, replace $y$ by two degree-two vertices with neighbour sets $\{x_1,x_3\}$ and
$\{x_2,x_4\}$. Delete $E(S)$ and omit $e_0$ if present. This bipartite graph is balanced by
Lemma~\ref{th:5}. A perfect matching would select one index of each parity, hence two consecutive
indices of $Y$. Match the remaining two vertices of $Y$ to one another and lift the matching to
realize $S$. We use no planarity of the split graph.

Choose $R\subseteq Q,T=N(R)$ as in \eqref{eq:3}. Write $a$ for the number of $q_1,q_2$ in $R$,
$c$ for the number of split vertices in $R$, and $h=1$ if $d$ exists and belongs to $R$, with
$h=0$ otherwise. Counting as in \eqref{eq:6} gives
\begin{equation}\label{eq:11}
  k=2a+c-3-2h\ge0,\qquad p_1,p_2\notin T.
\end{equation}
Expand the contracted component if it belongs to $R$, and delete the split vertices and the
vertices of $S$ from the expanded $R\cup T$ to obtain $W$. Put $O=V(H)\setminus (Y\cup S\cup W)$.

If $(a,c)=(1,1)$, then $d(W)\le 1+2+k=3$, although $W$ contains the two distinct neighbours of
the selected split vertex. If $(a,c)=(1,2)$, then $d(W\cup Y)\le 1+k=2$. If $(a,c)=(2,0)$, then
$d(W)\le 2+k=3$, forcing $q_1,q_2$ to have a common external neighbour. All are impossible. Only
$a=2$ and $c\ge 1$ remain.

\emph{$S$ contains no $x_i$.} In the original plane graph there is a path from $q_1$ to $q_2$ with interior in $W\cup Y$. To see this, replace any selected split vertices in the connected obstruction by the whole square $Y$. The external edges at $p_1,p_2$ enter $O$, as their ends represent vertices in $Q$ outside $R$. The disc exterior to $S$ therefore separates these edges into different components of $O$. But
\[ 6\le d(O)\le2+(4-2c)+k\le6. \]
Equality requires $c=1,h=0$ and two singleton components, both in $Q$. Both neighbours of the
unselected split vertex must be in $O$. Each such neighbour in $T$ would use a spare end and
decrease the bound by two. These neighbours belong to $P$, a contradiction.

\emph{$S$ contains $x_1=p_1$.} Write $p=p_2$. The split vertex adjacent to $x_1$ cannot be selected, since $x_1\notin T$. Hence $c=1$ and $x_2,x_4\in T$. The external edge of $p$ enters $O$. Only one further edge from $Y\cup S$ can enter $O$, namely $y_3x_3$. Consequently
\[ d(O)\le1+1+k\le4. \]
If $x_3\in T$, the upper bound drops by two, which is impossible. Thus $x_3\in O$, distinct from
the neighbour of $p$ in $O$, since they belong to different classes after contraction. Hence $O$
is connected, $d(O)=4,h=0$ and $k=2$.

Thicken the two closed faces and the joining edge $y_1x_1$ to a closed disc. In the complementary
disc the six attaching positions have cyclic order
\[ q_1,\ p,\ q_2,\ y_4,\ y_3,\ y_2 \]
up to exchanging $q_1,q_2$. There is a path from $p$ to $y_3$ through $O$. It separates $x_2$ and
$x_4$ in $W$, as shown in Figure~\ref{fig:2}. Since $d(W)\le 2+2+k=6$, there are exactly two
components, both singletons. Thus $W=\{x_2,x_4\}$. The neighbours of $q_1,q_2$ off $S$ belong to
$W$, and the order forces $q_1x_2,q_2x_4$. The resulting 5-cycles are facial.
\end{proof}

Every ordinary square avoiding $v$ must satisfy Lemma~\ref{th:12}, since a realizable one would
contradict our choice of $H$ and $v$. We first use this restriction to rule out adjacent squares.
We then count ordinary squares and admissible pentagons to eliminate the two types of
obstruction.

\begin{lemma}\label{th:13}
No square avoiding $v$ shares an edge with another square.
\end{lemma}

\begin{proof}
If $Y$ shares an edge with a square, we are in type~A with $e_0=x_1x_2$ after relabelling, and
$v\in \{x_1,x_2\}$ by Lemma~\ref{th:11}. The total curvature of $B$ is 14. The faces at $e_0$ are
the only odd faces. One is a triangle, and the other has length at least five, since a triangle
would again have to use the corner at $y$ between $x_1$ and $x_2$. There are at least five
quadrilateral faces. At most two meet $y$. Indeed, a square at $y$ avoiding $x_1,x_2$ gives an
admissible pentagon and hence a realizable 7-cycle avoiding $v$ by Lemma~\ref{th:6}, while at
each of $x_1,x_2$ only one corner avoids $e_0$.

Every square off $y$ is ordinary, since the corner avoiding $e_0$ at either endpoint uses its
edge to $y$. At least three such squares therefore avoid $v$. Each must contain $x_3$ or $x_4$ by
Lemma~\ref{th:12}, but each of these vertices is incident with at most one face off $y$. This is
impossible.
\end{proof}

In type~A at most one end of $e_0$ is an $x_i$. Consecutive ends are excluded by
Lemma~\ref{th:13}. Opposite ends would divide the exterior of $Y$ into two regions, each
containing one of the other external neighbours. Only four edges altogether are available to
their interiors.

Let $r$ count ordinary squares, $s$ those containing $v$, and $\lambda$ the quadrilateral faces
at $y$ that expand to admissible pentagons. Each corresponding 7-cycle must contain $v$. We have
\begin{equation}\label{eq:12}
  s+\lambda\le3.
\end{equation}
For $\lambda =0$ we even have $s\le 2$. If $v=x_i$, then $s\le 1$ and $\lambda \le 2$. In all
remaining cases with $\lambda >0$, the vertex $v$ is a middle vertex of the adjoining pentagon.
All faces counted by $s$ or $\lambda$ then occupy distinct corners there.

\begin{lemma}\label{th:14}
Let \(r,s,\lambda\) be as defined above. Then:
\begin{enumerate}
\item[(i)] in type~B, \(r=s\);
\item[(ii)] in type~A, either \(r=s\), or \(r=1\), \(s=0\), and \(\lambda\le 2\).
\end{enumerate}
\end{lemma}

\begin{proof}
Take an ordinary square $S$ avoiding $v$ if one exists. Write $S=x_1q_1pq_2x_1$ as in
Lemma~\ref{th:12}. The two pentagons there have singleton middle vertices. If both are
admissible, the resulting two realizable 7-cycles meet outside $Y$ only at $x_1\ne v$, which is
impossible. This excludes type~B.

In type~A, $x_1$ is not incident with $e_0$, since $S$ is ordinary. Thus one of $x_2,x_4$, say
$x_2$, is incident with $e_0$ and the other is not. The admissible pentagon through $x_4$ forces
$v=x_4$, since $v$ avoids $Y$ and $S$. A square off $y$ through $x_4$ must use $x_4q_2$ and hence
an edge of $S$, contrary to Lemma~\ref{th:13}. Thus $s=0$. A second ordinary square avoiding $v$
could only use $x_3$, since $x_1$ already has its unique face off $y$ in $S$. By
Lemma~\ref{th:12} it would need a middle vertex adjacent to $x_2$ by an edge other than $e_0$ or
$x_2y_2$. This can only be $q_1$, so the two squares would meet and share an edge. This again
contradicts Lemma~\ref{th:13}. Finally $\lambda \le 2$ since $v=x_4$.
\end{proof}

\emph{Conclusion of the proof.} Among the squares avoiding $v$, choose $Y$ maximizing $\dist_H(v,Y)=\min_{y\in Y}\dist_H(v,y)$.

In type~A there is no triangle in $B$ by Lemma~\ref{th:14}. There are at most two odd faces, so
total curvature 14 forces at least six quadrilateral faces. Each endpoint of $e_0$ meets at most
one such face, since the faces incident with the edge are odd. All remaining quadrilateral faces
contribute to $r+\lambda$. Thus $r+\lambda \ge 4$, contradicting \eqref{eq:12} and
Lemma~\ref{th:15}.

In type~B the total curvature is 18. The vertex $d$ is incident with at most one digon, since
adding two repeated neighbours to $D$ would give a cyclic cut of size at most three. The same
argument excludes a triple neighbour. Without a digon the contribution at $d$ is at most ten and
again $r+\lambda \ge 4$. With one digon it is at most twelve, so
\[ 3\le r+\lambda=s+\lambda\le3. \]
Equality forces all four remaining faces at $d$ to be quadrilaterals.

Let $dp$ be the digon and $q$ the third neighbour of $p$. The two flanking quadrilaterals have
boundaries $dpqp_jd$ for $j=1,2$, where $p_1\ne p_2$. If $q$ is ordinary, the set $D\cup
\{p,q,p_1,p_2\}$ has at most three outgoing edges while its complement contains $Y$. Hence $q=y$.
By the cyclic order, we may take $p=x_1$ and $\{p_1,p_2\}=\{x_2,x_4\}$. There are two edges from
$D$ to $x_1$ and one each to $x_2,x_4$. None of these three vertices can be on an ordinary
square. Only the sectors between $x_2,x_3$ and between $x_3,x_4$ can contribute to $\lambda$.

If $\lambda =0$ we would have $s=3$. If $\lambda =1$, then $s=2$ requires $v$ to be the middle
vertex of the admissible pentagon. Of its other two corners one meets $x_2$ or $x_4$, so at most
one can be ordinary. Therefore $\lambda =2$ and $s=1$. The two middle vertices $z_1,z_2$ are
distinct, since the faces on the two sides of $yx_3$ use different edges at $x_3$. Thus $v=x_3$.
The unique ordinary square is $x_3z_1uz_2x_3$. The two remaining faces at $d$
are quadrilaterals extending $dx_2z_1$ and $dx_4z_2$, respectively.
At $z_1$ the face between the edges to $x_2$ and $x_3$ already contains $y$,
so the face through $dx_2z_1$ must continue along $z_1u$. Similarly, the other
face continues along $z_2u$. Both close along $ud$, so the last edge leaving
$D$ ends at $u$. This accounts for every degree outside $D$.

Let $L=D\cup \{x_1\}$. The cyclic 4-edge-cut $\delta (L)$ has pairwise nonadjacent external
endpoints $y_1,x_2,x_4,u$. Since the cut is a matching, a square crossing it would join two of
these endpoints. Each endpoint is at distance two from $v=x_3$, so every vertex of $L$ is at
distance at least three. As $Y$ is at distance one, the maximality of $Y$ excludes squares in
$L$.

Outside $L$, the squares $Y$ and $x_3z_1uz_2x_3$ are joined only by $y_3x_3$ and the paths
$y_2x_2z_1$ and $y_4x_4z_2$. A cycle using two of these connections has length at least five.
Thus $H$ has exactly two squares. Choose a minimal cyclic 4-edge-cut shore $X\subseteq L$.
Proposition~\ref{th:7} gives a realizable 5- or 8-cycle in $X$, contradicting our choice of $H$
and $v$.\hfill$\square$

\medskip
\noindent\textbf{Sharpness.} Theorem~\ref{th:2} and the reduction in
Section~\ref{sec:2} give $s(G)\le 8$. To prove equality is possible, we construct a
graph of girth five in which no cycle of length at most seven is realizable.

We describe the tetrahedral fullerene $C_{28}(T_d)$ by an embedding that makes its matching
constraints explicit. Label the vertices of a tetrahedron $0,1,2,3$ and label each face by its
opposite vertex. Retain the four vertices $c_i$. Inside each face $f$ draw a hexagon whose
vertices alternate between corners $a_{i}^{f}$ and edge midpoints $p_{ij}^{f}=p_{ji}^{f}$. Thus
$p_{ij}^{f}$ lies between $a_{i}^{f}$ and $a_{j}^{f}$. Join each $c_i$ to its three corners. For
every tetrahedron edge $ij$ with incident faces $f,g$, join $p_{ij}^{f}$ to $p_{ij}^{g}$ and call
this edge the link at $ij$. Discard the original edges of the tetrahedron. The resulting plane
cubic graph $G_*$ has $4+12+12=28$ vertices. Its faces are the four hexagons and the twelve
pentagons
\[ P_{ij}=c_i\,a_i^f\,p_{ij}^f\,p_{ij}^g\,a_i^g\,c_i\qquad(i\ne j). \]
Every edge is on a face cycle, so the graph is bridgeless.

\begin{proposition}\label{th:15}
The graph $G_*$ has girth five and $s(G_*)=8$.
\end{proposition}

\begin{proof}
First, every cycle of length at most seven is facial. To see this, observe that the dual is
simple. Among the pentagons the dual adjacencies are the triples with a common first index and
the pairs $P_{ij},P_{ji}$. The hexagons are pairwise nonadjacent. The hexagon of a face $f$ is
adjacent to both orientations of its three edges. It follows that each dual triangle surrounds a
single primal vertex. Indeed, a triangle of pentagons has a common first index. A triangle with a
hexagon uses either two pentagons with the same first index on that face or the two orientations
of one edge of that face. By cut--cycle duality, $G_*$ is 3-edge-connected and every 3-edge-cut
isolates a vertex.

A triangle would be facial, and in its absence a square would also be facial, so the girth is
five. A chord of a cycle of length at most seven would make two cycles whose lengths sum to at
most nine. If such a chordless cycle has vertices on both sides, one side has at most three
outgoing edges and hence consists of a single vertex. Its three neighbours on the cycle must have
successive cyclic distances at least three, forcing length at least nine. This proves the
assertion.

\begin{figure}[htbp]
\centering
\includegraphics[width=\linewidth]{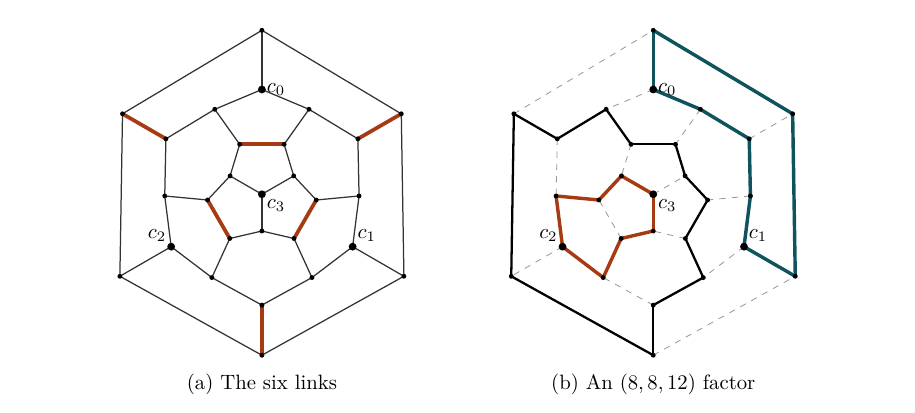}
\caption{The tetrahedral fullerene. The outer hexagon corresponds to face 3. The six heavy edges in (a) are the links. The dashed edges in (b) form a perfect matching, with the three complementary cycles drawn solid.}\label{fig:3}
\end{figure}

Consider a perfect matching $M$. Four corners are matched to the $c_i$, and the other eight
corners are matched to midpoints. The four remaining midpoints use exactly two links. A hexagon
cannot be a component of the complementary factor, as this would require its three links to lie
in $M$.

Suppose $P_{ij}$ is a component of that factor. Write $k,l$ for the other tetrahedron vertices
and let $f,g$ be the faces on $ijk,ijl$, respectively. The external edges of $P_{ij}$ force
$a_{i}^{f}$ to be matched to $p_{ik}^{f}$, and $p_{ij}^{f}$ to $a_{j}^{f}$, with the analogous
pairs on $g$. Thus links $ij,ik,il$ are forbidden. The vertex $c_i$ is matched to its corner on
$ikl$. In that face, the midpoints on $ik,il$ must therefore be matched to the corners at $k,l$,
respectively. This forces the link at $kl$.

The second link must be $jk$ or $jl$. If it is $jk$, then in the face $ijk$ both midpoints next
to the corner at $k$ are already matched, one to the corner at $i$ and one by the link at $jk$.
Thus this corner must be matched to $c_k$. In the face $jkl$, the two links $jk,kl$ also force
the corner at $k$ to be matched to $c_k$. This is impossible, and the alternative $jl$ is
symmetric. No pentagon is realizable. This proves $s(G_*)\ge 8$.

For the reverse inequality, use the strings $i,if,ijf$ for $c_i,a_{i}^{f},p_{ij}^{f}$
respectively, with $i<j$ in the last string. The rows below give cycles in cyclic order, as
illustrated in Figure~\ref{fig:3}(b).
\[ \begin{array}{r|l}
8&0,02,012,12,1,13,013,03\\
8&2,20,230,30,3,31,231,21\\
12&01,021,023,23,123,120,10,130,132,32,032,031
\end{array} \]
Each consecutive pair, including the last and first entries of each row, is adjacent by
construction. The three rows partition $V(G_*)$ and hence give the required 2-factor.
\end{proof}

\emph{Enumeration check.} Torrens \cite[Table 1]{ref16} lists 75 perfect matchings for this fullerene. The table below groups them by the cycle lengths of their complementary 2-factors. To reproduce the count, choose a free vertex with the fewest free neighbours, breaking ties lexicographically. Pair it with each free neighbour in turn and recurse on the remaining vertices. Discard branches with an isolated free vertex. When no vertices remain, record the sorted cycle lengths of the unused edges. Each matching determines a unique choice at every step and is counted exactly once.

\begin{center}
\begin{tabular}{lccccc}
\toprule
Lengths & $(8,8,12)$ & $(8,20)$ & $(9,19)$ & $(14,14)$ & $(28)$\\
\midrule
Perfect matchings & 3 & 24 & 24 & 6 & 18\\
\bottomrule
\end{tabular}
\end{center}

Neither bound relies on the enumeration. Proposition~\ref{th:15} establishes sharpness and,
together with the upper bound proved using Theorem~\ref{th:2}, completes the proof of Theorem~\ref{th:1}.

\section*{Declaration on the use of generative AI}

~~~~We used ChatGPT to help develop and refine the proofs, check the arguments and calculations, and revise the exposition.

\end{document}